\documentclass[11pt]{article}
\usepackage[utf8]{inputenc}
\usepackage{amsmath,amssymb,epsfig,bbm}
\usepackage{stmaryrd,mathabx}
\usepackage{comment}
\usepackage{color}
\usepackage[T1]{fontenc}

\usepackage{interval}

\usepackage[textsize=tiny,textwidth=20mm]{todonotes}
\usepackage{enumitem}
\usepackage{varwidth}
\setlist{nolistsep}
\usepackage{hyperref}
\usepackage{mathtools}

\usepackage{amsthm}

\newtheorem{defi}{Definition}
\newtheorem{prop}[defi]{Proposition}
\newtheorem{theo}[defi]{Theorem}
\newtheorem{theofr}[defi]{Théorème}
\newtheorem{conj}[defi]{Conjecture}
\newtheorem{lemm}[defi]{Lemma}
\newtheorem{lemmfr}[defi]{Lemme}
\newtheorem{coro}[defi]{Corollary}

\theoremstyle{definition}
\newtheorem{rema}[defi]{Remark}
\newtheorem{exem}[defi]{Example}
\newtheorem{exems}[defi]{Examples}

\newcommand{\bdefi}{\begin{defi}}
\newcommand{\edefi}{\end{defi}}
\newcommand{\bprop}{\begin{prop}}
\newcommand{\eprop}{\end{prop}}
\newcommand{\btheo}{\begin{theo}}
\newcommand{\etheo}{\end{theo}}
\newcommand{\btheofr}{\begin{theofr}}
\newcommand{\etheofr}{\end{theofr}}
\newcommand{\blemm}{\begin{lemm}}
\newcommand{\elemm}{\end{lemm}}
\newcommand{\blemmfr}{\begin{lemmfr}}
\newcommand{\elemmfr}{\end{lemmfr}}
\newcommand{\brema}{\begin{rema}}
\newcommand{\erema}{\end{rema}}
\newcommand{\bexer}{\begin{exem}}
\newcommand{\eexer}{\end{exem}}
\newcommand{\bexems}{\begin{exems}}
\newcommand{\eexems}{\end{exems}}
\newcommand{\bconj}{\begin{conj}}
\newcommand{\econj}{\end{conj}}
\newcommand{\bcoro}{\begin{coro}}
\newcommand{\ecoro}{\end{coro}}
\newcommand{\dem}{\noindent{\bf Proof. }}

\usepackage{mathrsfs}
\renewcommand\mathcal{\mathscr}

\renewcommand{\H}{{\cal H}}
\newcommand{\I}{{\cal I}}

\newcommand{\M}{{\cal M}}
\newcommand{\N}{{\cal N}}
\newcommand{\OOO}{{\cal O}}

\newcommand{\maths}[1]{{\mathbb #1}}  

\newcommand{\CC}{\maths{C}}

\newcommand{\FF}{\maths{F}}
\newcommand{\HH}{\maths{H}}

\newcommand{\KK}{\maths{K}}

\newcommand{\NN}{\maths{N}}

\newcommand{\PP}{\maths{P}}
\newcommand{\QQ}{\maths{Q}}
\newcommand{\RR}{\maths{R}}

\newcommand{\ZZ}{\maths{Z}}

\newcommand{\aaa}{{\mathfrak a}}
\newcommand{\bbb}{{\mathfrak b}}

\newcommand{\ra}{\rightarrow}
\newcommand{\bs}{\backslash}
\newcommand{\sm}{\smallsetminus}

\newcommand{\wt}[1]{{\widetilde{#1}}}

\newcommand{\ga}{\gamma}
\newcommand{\Ga}{\Gamma}

\newcommand{\cqfd}{\hfill$\Box$}

\newcommand{\arcosh}{\operatorname{arcosh}}

\newcommand{\bigO}{\operatorname{O}}

\newcommand{\card}{\operatorname{Card}}

\newcommand{\id}{\operatorname{id}}
\renewcommand{\Im}{\operatorname{Im}}

\newcommand{\nod}{\mathbf d}
\newcommand{\Motonod}{\wh{\mathbf d}}
\newcommand{\Naivenod}{\mathbf d}
\newcommand{\Nr}{\operatorname{{\tt N}}}

\renewcommand{\Re}{\operatorname{Re}}

\newcommand{\smallo}{\operatorname{o}}
\newcommand{\ssm}{\!\smallsetminus\!}

\newcommand{\Vol}{\operatorname{Vol}}

\newcommand{\hdr}{{\HH}^2_\RR}
\newcommand{\htr}{{\HH}^3_\RR}

\newcommand{\PSL}{\operatorname{PSL}}
\newcommand{\SL}{\operatorname{SL}}

\newcommand{\SLOK}{\operatorname{SL}_{2}(\OOO_K)}
\newcommand{\PSLOK}{\operatorname{PSL}_{2}(\OOO_K)}

\newcommand{\PSLC}{\operatorname{PSL}_{2}(\CC)}

\newcommand{\PSLR}{\operatorname{PSL}_{2}(\RR)}

\newcommand{\PSLZ}{\operatorname{PSL}_{2}(\ZZ)}

\newcounter{fig}

\usepackage[percent]{overpic}
\usepackage{pict2e}

\title{On the binary additive divisor problem \\
  and divergent geodesics}
\author{Jouni Parkkonen \and Fr\'ed\'eric Paulin}
\date{\today}

\begin{document}
\bibliographystyle{../alphanum}
\maketitle
\begin{abstract} 
Using an asymptotic counting result of common perpendiculars between
divergent geodesics in real hyperbolic orbifolds, we confirm a
conjecture of Moto\-ha\-shi on the binary additive divisor problem in
imaginary quadratic number fields.
\end{abstract}

\section{Introduction}
\label{sec:intro}

Given a number field $K$ with ring of integers $\OOO_K$, the map
$d_K:\OOO_K\ssm\{0\}\ra\NN$ which associates to $x\in\OOO_K$ the
number of ideals of $\OOO_K$ dividing the principal ideal $(x)$, is a
well-known arithmetic function. The {\it binary additive divisor
  problem} studies the asymptotic behaviour, as the norm of $x\in
\OOO_K$ tends to $+\infty$, of the product $d_K(x)\,d_K(x+k)$ for a
{\it shift} $k\in\OOO_K$.  Pioneered by Ingham in \cite{Ingham27}, the
error terms in the asymptotics as $X\ra+\infty$ of the sum
$\sum_{x\in\ZZ\ssm\, \{0,-k\} \,:\; |x|\le X} d_\QQ(x)\,d_\QQ(x+k)$
have been steadily improved, see for instance
\cite{Estermann31,HeathBrown79, Motohashi94}. The aim of this paper is
to study by a geometric approach the particular shift $k=1$ for all
imaginary quadratic number fields (which have finitely many units).

Let $K$ be an imaginary quadratic number field, with discriminant
$D_K$, ring of integers $\OOO_K$ and Dedekind zeta function $\zeta_K$.
We denote by $\Naivenod_K:\OOO_K\ssm\{0\}\to\NN$ the (naive) {\em
  number of divisors function} of $\OOO_K$, with
$\Naivenod_K(x)=\card\{d\in \OOO_K\ssm\{0\}:d\mid x\}$ for every $x\in
\OOO_K\ssm\{0\}$.

\btheo\label{theo:mainarithintro} As $X\ra+\infty$, we
have
\[
\sum_{x\in\OOO_K\,\ssm\,\{0,-1\}\,:\; |x|^2\le X}
\Naivenod_K(x)\,\Naivenod_K(x+1) =
\frac{8\,\pi^3}{|D_K|^{3/2}\,\zeta_K(2)}\; X(\ln X)^2+\bigO(X \ln X)\,.
\]
\etheo

In Remark \ref{rem:Moto} \hyperlink{Moto2}{(2)}, we show that this
result confirms (for the shift $k=1$) a conjecture of Motohashi
\cite[p.~277]{Motohashi01} for $K=\QQ(i)$, and gives a generalization
of it to any imaginary quadratic number field.  
In the special case $K=\QQ(i)$ of Theorem
\ref{theo:mainarithintro}, 
see also \cite{SavVar03} with a less explicit constant, and the
recent result \cite[Theo.~6.8]{DasGonMuk26},
both valid for a general shift $k\in\ZZ[i]$. 
 
The proof of Theorem \ref{theo:mainarithintro} given in Section
\ref{sec:motohashi} uses arithmetic hyperbolic $3$-manifolds.  Let
$\htr$ be the upper halfspace model of the $3$-dimensional real
hyperbolic space, let $M$ be the Bianchi orbifold $\PSL_2(\OOO_K)\bs
\htr$, and let $\ell$ be the image in $M$ of the vertical axis of
$\htr$. Then $\ell$ is a divergent geodesic, that is, a geodesic in
$M$ which is a proper map. The key idea is to link (this is new and
not immediate) the counting of the binary additive divisor problem
with the counting of common perpendicular arcs between $\ell$ and
itsef. Then we apply an asymptotic counting result of common
perpendiculars between divergent geodesics, stated in Theorem
\ref{theo:divergentperp2} and proved in \cite{ParPau27b}.

In the very special case when $M=\PSLZ\bs\hdr$ is the modular
orbifold, we prove in Section \ref{sec:ingham} that Theorem
\ref{theo:divergentperp2} follows from already known arithmetic
results on the binary additive divisor problem for $K=\QQ$. The
asymptotic development of \cite{Estermann31} confirms that the general
error term obtained in Theorem \ref{theo:divergentperp2} is of the
correct order, see Equations \eqref{eq:badpz} and
\eqref{eq:inghamgeom}. It might be possible, using arithmetic methods,
to improve our error term given by Theorem \ref{theo:mainarithintro}
to an asymptotic development similar to the one of Equation
\eqref{eq:badpz}, see Remark \ref{rem:Moto} \hyperlink{Moto3}{(3)} for
more detailed speculations.

In \cite{ParPau27c}, we study the binary additive divisor problem in
general function fields, for the particular shift $k=1$, by using an
asymptotic counting result for the common perpendiculars between two
divergent geodesics in a Bruhat-Tits tree quotient. See also
\cite[Theo.~1.1 Rem.~1.3]{FloLalMalSah26} and its references, in the
very special case when $K=\FF_q(Y)$, for any shift $k\in\FF_q[Y]$, and
with more precisions on the error term.

\medskip
\noindent{\small {\it Acknowledgements:} This research was supported
  by the French-Finnish CNRS IEA PaCap.}

\section{Common perpendiculars between
divergent geodesics}
\label{sec:background}

In this section, we state the geometric tool that we will use in
Section \ref{sec:motohashi}. We refer to \cite{ParPau27b} for more
information.

Let $M$ be a noncompact finite volume complete connected real
hyperbolic orbifold of dimension $n$. A locally geodesic line $\ell:
\RR\to M$ that is a proper mapping is a {\em divergent geodesic} in
$M$. With $D$ the image of $\ell$, we denote by $m(D)$ the order of
the pointwise orbifold stabiliser of $D$. We say that $D$ is {\em
  reversible} if $\ell$ has a lift $\wt\ell$ to the Riemannian
universal cover $\wt M$ of $M$ such that an element of the covering
group exchanges the two endpoints at infinity of $\wt\ell$. Let
$\iota_{\rm rev} (D)=1$ if $D$ is reversible, and $\iota_{\rm rev}
(D)=2$ otherwise.

Let $D^+$ and $D^-$ be the images of two divergent geodesics in $M$.
A {\em common perpendicular} $\alpha$ between $D^-$ and $D^+$ is a
locally geodesic path in $M$ starting perpendicularly from $D^-$ and
arriving perpendicularly to $D^+$. The {\it multiplicity} of $\alpha$
is the inverse of the order of its orbifold stabilizer. For $s>0$, we
denote by $\N_{D^-,D^+}(s)$ the number (counted with multiplicities)
of common perpendiculars between $D^-$ and $D^+$ with length at most
$s$.

\btheo\label{theo:divergentperp2}\cite[Theorem 6]{ParPau27b} As
$s\to+\infty$, we have
\[
\N_{D^-,D^+}(s)=\frac{(n-1)\;\pi^{\frac{n}{2}-1}\;\Ga(\frac{n}{2})
  \,\iota_{\rm rev}(D^-)\,\iota_{\rm rev}(D^+)}
  {2^{n+1}\;\Ga(\frac{n+1}{2})^2\;m(D^-)\;m(D^+)\;\Vol M}\;
  s^2\, e^{(n-1) \,s}+ \bigO\big(s\;e^{(n-1) \,s}\,\big)\,.\;\;\Box
\]
\etheo

\section{On the binary additive divisor problem for integers}
\label{sec:ingham}

In this section, as a warm-up for Section \ref{sec:motohashi}, we
discuss the connection of Theorem \ref{theo:divergentperp2} with the
binary additive divisor problem in $\QQ$ (see Proposition
\ref{prop:relatcommperpbinadddiv}) and we prove that the error term
obtained in Theorem \ref{theo:divergentperp2} is optimal.

Let $\nod:\NN\ssm\{0\}\ra \NN\ssm\{0\}$ be the {\em number of divisors
  function} of the natural numbers, defined by $n\mapsto \card\{d\in
\NN\ssm\{0\}:d\mid n\}= \frac{1}{2}\,\card\{d\in \ZZ\ssm\{0\}:d\mid
n\}$. In order to link the asymptotic study as $n\ra+\infty$ of the
sum $\sum_{k=1}^n\nod(k)\,\nod(k+1)$ with the counting problem of
common perpendiculars between divergent geodesics, we introduce the
following notation.

Let $\hdr=\big(\{z=x+iy\in\CC:y>0\},\;ds^2=\frac{dx^2+dy^2}{y^2}\big)$
be the upper halfplane model of the real hyperbolic plane, whose
boundary at infinity is $\partial_\infty\hdr= \RR\cup \{\infty\}$.
For $\KK=\RR,\CC$, we
denote by $\begin{bsmallmatrix} a&b \\ c&d \end{bsmallmatrix}$ the
image in $\PSL_2(\KK)$ of $\begin{psmallmatrix}a&b\\c&d\end{psmallmatrix}
\in\SL_2(\KK)$. The group $\PSLR$ acts isometrically and faithfully by
homographies on $\hdr$, by the map $(\ga,z)\mapsto \ga\cdot z=
\frac{az+b}{cz+d}$ for $z\in\hdr$ and $\ga= \begin{bsmallmatrix} a&b
  \\ c&d\end{bsmallmatrix}\in\PSLR$. Let $\Ga_\ZZ= \PSL_2(\ZZ)$ be the
{\em modular group}. The {\em modular orbifold} $\Ga_\ZZ\bs\hdr$
is a noncompact complete connected real hyperbolic orbifold of volume
$\frac\pi 3$. Let $\wt \Delta$ be the geodesic line in $\hdr$ with
points at infinity $0$ and $\infty$. Then $\wt \Delta$ is reversible,
since its global stabilizer is $\Ga_{\wt \Delta}= \big\{\id,
\begin{bsmallmatrix} 0&-1 \\ 1&0 \end{bsmallmatrix}\big\}$. Let $\Delta$
be the image of $\wt \Delta$ in $\Ga_\ZZ\bs\hdr$. We start by proving
a quantitative complement to \cite[Lemma 11 (i)]{ParPau27b}.

\blemm \label{lem:travaildivgeodmodularbis} Let
$\ga=\begin{bsmallmatrix} a&b\\c&d\end{bsmallmatrix} \in\Ga_\ZZ$ with
$a,b,c,d>0$. Then $\wt\Delta$ and $\ga\cdot\wt\Delta$ have a common
perpendicular, whose length is $\lambda= \arcosh(1+2bc)$.
\elemm

Figure
\addtocounter{fig}{1}\hyperlink{autocommperpDelta}{\arabic{fig}}\addtocounter{fig}{-1}
shows in black some of the $\Ga_\ZZ$-translates of $\wt\Delta$ in
$\hdr$. The six closest points to the vertical geodesic $\wt\Delta$ on
the $\Ga_\ZZ$-translates contained in $\{z\in\hdr:\Re z>0\}$ at distance
$\arcosh(9)$ are drawn in red.  These points correspond to $bc=4$ with
the above notation. The green arcs are the corresponding common
perpendiculars.

\begin{center}
\begin{overpic}[width=0.95\textwidth,tics=10]{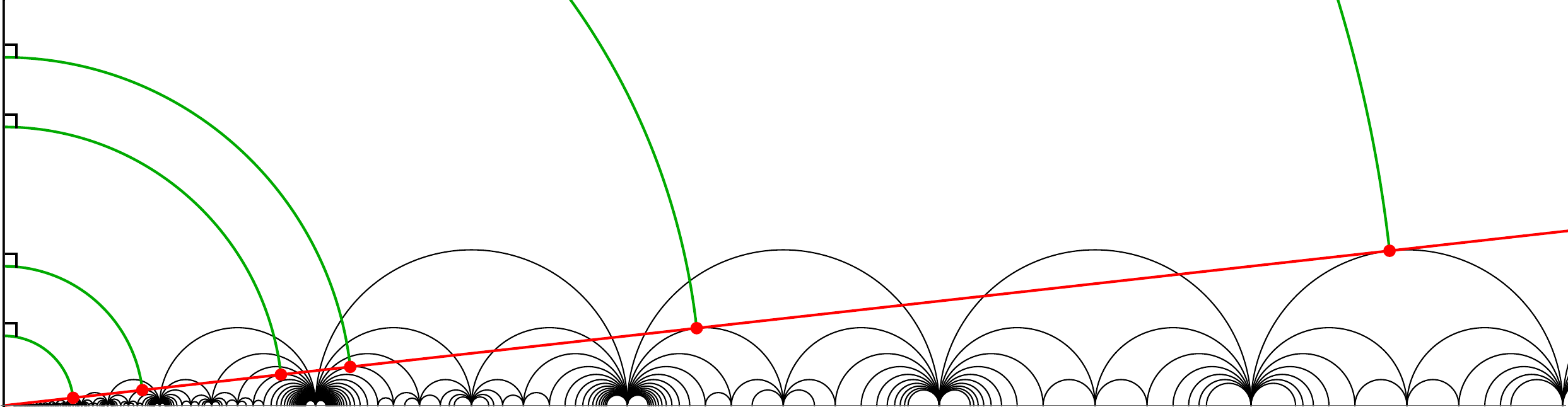}
  \put (-1,-2.5) {$0$}
 \put (19.5,-2.5) {$1$}
  \put (39.25,-2.5) {$2$}
  \put (59,-2.5) {$3$}
    \put (79,-2.5) {$4$}
     \put (99,-2.5) {$5$}
     \put (-2,10) {$\frac{1}{2}$}
     \put (-2,20) {$1$}
\end{overpic}
\end{center}
\vspace*{-0.4cm}\addtocounter{fig}{1}
\begin{center}
{\small Figure \arabic{fig}~: \hypertarget{autocommperpDelta}{Common
    perpendiculars between $\wt\Delta$ and its translates}.}
\end{center}

\dem Let $x=\frac{b}{d}$ and $y=\frac{a}{c}$, which are the two
endpoints at infinity of $\ga\cdot\wt\Delta$. Since $a,b,c,d>0$ and
$ad-bc=1$, we have $ad>bc$, hence $0<x<y$. Thus $\wt\Delta$ and
$\ga\cdot\wt\Delta$ have a common perpendicular, which is a segment of
the Euclidean halfcircle centered at $0$ that intersects $\ga\cdot
\wt\Delta$ at a right angle, see Figure
\addtocounter{fig}{1}\hyperlink{computcommperp}{\arabic{fig}}\addtocounter{fig}{-1}.

\begin{center}
  \begin{picture}(0,0)%
\includegraphics{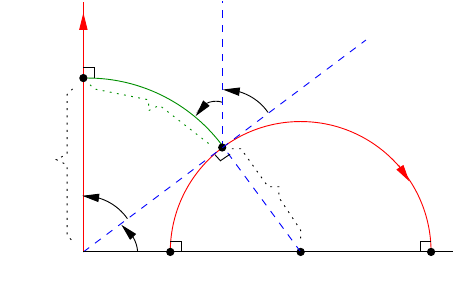}%
\end{picture}%
\setlength{\unitlength}{3812sp}%
\begingroup\makeatletter\ifx\SetFigFont\undefined%
\gdef\SetFigFont#1#2#3#4#5{%
  \reset@font\fontsize{#1}{#2pt}%
  \fontfamily{#3}\fontseries{#4}\fontshape{#5}%
  \selectfont}%
\fi\endgroup%
\begin{picture}(3762,2381)(-599,-1345)
\put(766,-1231){\makebox(0,0)[lb]{\smash{{\SetFigFont{11}{13.2}{\rmdefault}{\mddefault}{\updefault}{\color[rgb]{0,0,0}$x$}%
}}}}
\put(2926,-1231){\makebox(0,0)[lb]{\smash{{\SetFigFont{11}{13.2}{\rmdefault}{\mddefault}{\updefault}{\color[rgb]{0,0,0}$y$}%
}}}}
\put(1756,-1276){\makebox(0,0)[lb]{\smash{{\SetFigFont{11}{13.2}{\rmdefault}{\mddefault}{\updefault}{\color[rgb]{0,0,0}$\frac{x+y}{2}$}%
}}}}
\put(2431,569){\makebox(0,0)[lb]{\smash{{\SetFigFont{11}{13.2}{\rmdefault}{\mddefault}{\updefault}{\color[rgb]{0,0,1}$L_{x,y}$}%
}}}}
\put(-89,749){\makebox(0,0)[lb]{\smash{{\SetFigFont{11}{13.2}{\rmdefault}{\mddefault}{\updefault}{\color[rgb]{1,0,0}$\wt\ell$}%
}}}}
\put(541,-16){\makebox(0,0)[lb]{\smash{{\SetFigFont{11}{13.2}{\rmdefault}{\mddefault}{\updefault}{\color[rgb]{0,.56,0}$\lambda$}%
}}}}
\put(-19,-1151){\makebox(0,0)[lb]{\smash{{\SetFigFont{11}{13.2}{\rmdefault}{\mddefault}{\updefault}{\color[rgb]{0,0,0}$0$}%
}}}}
\put(1711,-466){\makebox(0,0)[lb]{\smash{{\SetFigFont{11}{13.2}{\rmdefault}{\mddefault}{\updefault}{\color[rgb]{0,0,0}$\frac{y-x}{2}$}%
}}}}
\put(2791,-331){\makebox(0,0)[lb]{\smash{{\SetFigFont{11}{13.2}{\rmdefault}{\mddefault}{\updefault}{\color[rgb]{1,0,0}$\ga\cdot\wt\ell$}%
}}}}
\put(541,-916){\makebox(0,0)[lb]{\smash{{\SetFigFont{11}{13.2}{\rmdefault}{\mddefault}{\updefault}{\color[rgb]{0,0,0}$\phi$}%
}}}}
\put(1021,259){\makebox(0,0)[lb]{\smash{{\SetFigFont{11}{13.2}{\rmdefault}{\mddefault}{\updefault}{\color[rgb]{0,0,0}$\phi$}%
}}}}
\put(226,-526){\makebox(0,0)[lb]{\smash{{\SetFigFont{11}{13.2}{\rmdefault}{\mddefault}{\updefault}{\color[rgb]{0,0,0}$\frac{\pi}{2}\!-\!\phi$}%
}}}}
\put(1386,379){\makebox(0,0)[lb]{\smash{{\SetFigFont{11}{13.2}{\rmdefault}{\mddefault}{\updefault}{\color[rgb]{0,0,0}$\frac{\pi}{2}\!-\!\phi$}%
}}}}
\put(-584,-331){\makebox(0,0)[lb]{\smash{{\SetFigFont{11}{13.2}{\rmdefault}{\mddefault}{\updefault}{\color[rgb]{0,0,0}$\sqrt{xy}$}%
}}}}
\end{picture}%

\end{center}
\vspace*{-0.8cm}\addtocounter{fig}{1}
\begin{center}
{\small Figure \arabic{fig}~: \hypertarget{computcommperp}{Computation of lengths of common
    perpendiculars}.}
\end{center}
The intersection point is the unique point on $\ga\cdot\wt\Delta$
where a Euclidean line $L_{x,y}$ through the origin is tangent to
$\ga\cdot\wt\Delta$. If $\phi\in\interval[open]0\pi$ is the angle that
$L_{x,y}$ makes with the positive real line at the origin, then
$\sin\phi=\frac{\frac{y-x}2}{\frac{y+x}2} =\frac{y-x}{y+x}$.  By the
angle of parallelism formula (see for instance \cite[Thm.~7.9.1
  (ii)]{Beardon83}) and since $ad-bc=1$, the length $\lambda$ of the
common perpendicular from $\wt\Delta$ to $\ga\cdot\wt\Delta$ is
\[
\lambda= \arcosh\Big(\frac 1{\sin\phi}\Big)=
\arcosh\Big(\frac{y+x}{y-x}\Big)=\arcosh
\Big(\frac{\frac{a}{c}+\frac{b}{d}}{\frac{a}{c}-\frac{b}{d}}\Big)
=\arcosh(1+2bc)\;.\quad\Box
\]

\bprop\label{prop:relatcommperpbinadddiv}
For every $s>0$, we have $\displaystyle \N_{\Delta,\Delta}(s)=
\sum_{k=1}^{\lfloor \frac 12(\cosh s-1)\rfloor}\nod(k)\,\nod(k+1)$.
\eprop

\dem By \cite[Lemma 11 (ii)]{ParPau27b} and the comment above it, the
number $\N_{\Delta,\Delta}(s)$ is equal to the number of
$\Ga_\ZZ$-translates $\begin{bsmallmatrix} a&b\\c&d\end{bsmallmatrix}
\cdot \wt \Delta$ of $\wt \Delta$ with $a,b,c,d>0$, that are at
distance at most $s$ from $\wt \Delta$. The set of
$\Ga_\ZZ$-translates of $\wt \Delta$ is in bijection with the set of
right cosets $\Ga_\ZZ/\Ga_{\wt \Delta}$. Hence by Lemma
\ref{lem:travaildivgeodmodularbis}, $\N_{\Delta,\Delta}(s)$ is the
number of quadruples $(a,b,c,d)$ of positive integers such that
$ad-bc=1$ and $\arcosh(1+2bc)\leq s$, or equivalently $bc\leq n=
\big\lfloor\frac{1}{2}(\cosh s-1)\big\rfloor$ since $bc$ is a positive
integer. This number is $\sum_{k=1}^{n}\nod(k)\,\nod(k+1)$.  \cqfd

\medskip
Let us now relate Theorem \ref{theo:divergentperp2} (in the special
case $n=2$ and $\Ga_\ZZ=\PSL_2(\ZZ)$) with the known asymptotic
result on the binary additive divisor problem in $\ZZ$.  After the
work of Ingham \cite[p.~205]{Ingham27} and  Estermann
\cite{Estermann31}, 
we know that there exist $a_1,a_2\in\RR$ such that 
\begin{equation}\label{eq:badpz}
  \sum_{k=1}^n\nod(k)\,\nod(k+1)=
  \frac 6{\pi^2}\, n(\ln n)^2+a_1\,n\ln n+a_2\,n+
\bigO(n^{\frac{5}{6}})\,,
\end{equation}
with a
simplified version of the best known error term, see for
instance \cite[Thm.~2]{HeathBrown79} and \cite[Coro.~1]{Motohashi94}.  
Using \cite[Eq.~(36)]{Estermann31}, we can compute the estimate
$a_1\simeq 1.574>0$.  By Proposition \ref{prop:relatcommperpbinadddiv}
and since $\lfloor \frac 12(\cosh s-1)\rfloor=\frac{1}{4} e^s+
\bigO(1)$, we thus have
\begin{equation}\label{eq:inghamgeom}
  \N_{\Delta,\Delta}(s)= 
  \sum_{k=1}^{\lfloor \frac 12(\cosh s-1)\rfloor}\nod(k)\,\nod(k+1)=
  \frac {3}{2\,\pi^2}\, s^2e^s+b_1\, s\, e^s +b_2\, e^s+
  \bigO(e^{\frac{5}{6}s})\,,
\end{equation}
where $b_1=\frac{a_1}{4}-\frac{6\ln 2}{\pi^2}\simeq -0,028\ne 0$.
Equation \eqref{eq:inghamgeom} agrees with the asymptotic
\[
\N_{\Delta,\Delta}(s)=
\frac{3}{2\pi^2}\,s^2e^{ s}+ \bigO(s\,e^{ s})
\]
given by Theorem \ref{theo:divergentperp2}, as seen in
\cite[Eq.~(72)]{ParPau27b}.  Furthermore, Equation
\eqref{eq:inghamgeom} gives an explicit nonzero term of the order $s\,
e^s$ and an error term of strictly smaller order.  This shows that the
size of the error term in Theorem \ref{theo:divergentperp2} is
optimal.

\section{The binary additive divisor problem for
  imaginary quadratic integers}
\label{sec:motohashi}

In this section, we use the geometric Theorem
\ref{theo:divergentperp2} in order to study the asymptotic binary
additive divisor problem for imaginary quadratic integers, confirming
a particular case of a conjecture of Motohashi
\cite[p.~277]{Motohashi01}.

Let $K, D_K,\OOO_K,\zeta_K$ and $\Naivenod_K$ be as before the
statement of Theorem \ref{theo:mainarithintro}.  Recall that the order
$|\OOO_K^\times|$ of the group of units $\OOO_K^\times$ of $\OOO_K$ is
equal to $4$ when $D_K=-4$, to $6$ when $D_K=-3$, and to $2$ otherwise.

\medskip\noindent {\bf Proof of Theorem \ref{theo:mainarithintro}. }
We start the proof by describing the relevant geometric framework.
Let $\htr=\big(\{(z,v)\in\CC\times\RR:v>0\},\;ds^2=
\frac{|dz|^2+dv^2}{v^2}\big)$ be the upper halfspace model of the real
hyperbolic $3$-space. Its boundary at infinity is
$\partial_\infty\htr= (\CC\times\{0\})\cup \{\infty\}$, that we
identify with $\PP^1(\CC)=\CC\cup\{\infty\}$. The group $\PSLC$ acts
faithfully on $\partial_\infty\htr$ by the (complex) homographies
$(\ga,z)\mapsto \ga\cdot z= \frac{az+b}{cz+d}$ for $z\in\htr$ and
$\ga= \begin{bsmallmatrix} a&b \\ c&d\end{bsmallmatrix}\in\PSLC$.
Then $\PSLC$ acts isometrically and faithfully on $\htr$, by the
Poincaré extensions of the homographies.  The {\em Bianchi group}
$\Ga_{\!\OOO\!_K}=\PSLOK=\SLOK/\{\pm\id\}$ is a nonuniform arithmetic
lattice in $\PSLC$, with set of parabolic fixed points $\PP^1(K)=K\cup
\{\infty\}$. The {\em Bianchi orbifold} $M_{\OOO\!_K}=
\Ga_{\!\OOO\!_K} \bs\htr$ is a noncompact finite volume complete
connected real hyperbolic orbifold. Its number of cusps
$\card\,(\Ga_{\!\OOO\!_K}\bs\PP^1(K))$ is equal to the class number of
$K$, see for instance \cite[\S 7.2]{ElsGruMen98}. A geodesic line in
$M_{\OOO\!_K}$ is divergent if and only if it has a lift to $\htr$
whose points at infinity both belong to $\PP^1(K)$.

Let $\wt\ell:t\mapsto (0,e^t)$ be the geodesic line in $\htr$ through
$(0,1)\in\htr$ at time $t=0$, with endpoints at infinity $ 0$ and
$\infty$. Then $\ell=\Ga_{\!\OOO\!_K}\wt \ell$ is a divergent geodesic
in $M_{\OOO\!_K}$, converging at both $-\infty$ and $+\infty$ to the
cusp $\Ga_{\!\OOO\!_K}\cdot\infty$ of $M_{\OOO\!_K}$. The pointwise
stabilizer in $\Ga_{\!\OOO\!_K}$ of the image $\wt \Delta =
\wt\ell(\RR)$ of $\wt \ell$ is the group consisting of the diagonal
elements $\begin{bsmallmatrix} u&0\\ 0&\overline
u\end{bsmallmatrix}$ for $u\in\OOO_K^\times$. The (global) stabilizer
$\Ga_{\wt \Delta}$ of $\wt \Delta$ in $\Ga_{\!\OOO\!_K}$ is the finite
group generated by the involution $\iota=\begin{bsmallmatrix} 0&-1
\\1&\ \; 0\end{bsmallmatrix} \in \Ga_{\!\OOO\!_K}$ and the pointwise
stabilizer. Hence $\ell$ is reversible since $\iota$ exchanges the two
points at infinity of $\wt \ell$.  Hence, with $\Delta= \ell(\RR)=
\Ga_{\!\OOO\!_K}\wt \Delta$ the image of $\ell$, and with $m(\Delta)$
and $\iota_{\rm rev}(\Delta)$ defined in Section \ref{sec:background},
we have
\begin{equation}\label{eq:stabfixDelta}
  m(\Delta)=\frac{|\OOO_K^\times|}{2},\quad \iota_{\rm rev}(\Delta)=1
  \quad\text{and}\quad |\Ga_{\wt \Delta}|=|\OOO_K^\times|\,.
\end{equation}
In particular, $m(\Delta)=1$ unless $D_K=-3$ or $D_K=-4$.

For every $k\in \OOO_K\ssm\{0,1\}$, the product $\nod_K(k)\,
\nod_K(k-1)$ is the number of representations of $1$ as the difference
$ad-bc$ for a quadruple $(a,b,c,d)$ of elements of $\OOO_K\ssm\{0\}$
such that $ad=k$ and $bc=k-1$.  Hence
\begin{equation}\label{eq:ddKtoSLO}
  \nod_K(k)\,\nod_K(k-1)=\card
  \big\{\ga=\begin{psmallmatrix}a&b\\c&d\end{psmallmatrix}
    \in\SLOK:a\,b\,c\,d\neq 0,\;ad=k\big\}\,.
\end{equation}

Let $\ga=\begin{bsmallmatrix} a&b\\c&d \end{bsmallmatrix}
\in\Ga_{\!\OOO\!_K}$. Note that $\ga\cdot\infty=\frac{a}{c}$ and
$\ga\cdot0=\frac{b}{d}$. The intersection $\partial_\infty(\ga\wt
\Delta)\cap\partial_\infty\wt \Delta$ of the sets of points at
infinity of $\ga \wt\Delta$ and $\wt\Delta$ is nonempty if and only if
$\ga\cdot\infty= \infty$ or $\ga\cdot 0=0$ or $\ga\cdot0=\infty$ or
$\ga\cdot\infty=0$, that is, if and only if $c=0$ or $b=0$ or $d=0$ or
$a=0$ respectively. Hence the geodesic lines $\wt \Delta$ and $\ga\wt
\Delta$ have no common endpoint at infinity if and only if $a\,b\,c\,d
\ne 0$.  Let us consider the horoball $\H_\infty= \{(z,v)\in\htr:v\geq
1\}$ in $\htr$. Let $\Ga_\infty$ be the stabiliser in
$\Ga_{\!\OOO\!_K}$ of the point at infinity $\infty$. The elements of the $\Ga_{\!\OOO\!_K}$-equivariant
family $(\ga\H_\infty)_{\ga\in \Ga_{\!\OOO\!_K}/\Ga_\infty}$ have
pairwise disjoint interiors, see for instance \cite[Chap.~2, Coro.~3.3]{ElsGruMen98}. The geodesic line $\wt \Delta$ is
contained in $\H_\infty\cup \iota\H_\infty$. The horoballs $\H_\infty$
and $\iota\H_\infty$ are tangent at their unique intersection point
$(0,1)\in\htr$, hence the only horoballs of the above family
containing $(0,1)$ are $\H_\infty$ and $\iota\H_\infty$. Thus, if
$a\,b\,c\,d \ne 0$, then the geodesic lines $\wt \Delta$ and $\ga\wt \Delta$ 
have an empty intersection, therefore have a common
perpendicular.

Let $\lambda_\ga= d(\wt \Delta,\ga\wt \Delta)=d(p,q)>0$ be the length
of the common perpendicular $[p,q]$ between $\wt \Delta$ and $\ga\wt
\Delta$, with $p\in \wt\Delta$. Let $\theta_\ga$ be the angle at $p$
between the parallel transport of the oriented geodesic line $\ga
\wt\Delta$ along $[p,q]$ and the oriented geodesic line $\wt\Delta$.
By \cite[Lemma 2.2]{ParPau11MZ} and since $ad-bc=1$, we have
\begin{equation}\label{eq:complexlengthbianchi}
  \cosh\lambda_\ga+\cos\theta_\ga=
  2\,\frac{|\gamma\cdot\infty|}{|\gamma\cdot\infty-\gamma\cdot 0|}
  =2\,|ad|\,.
\end{equation}
For all $\lambda\geq 0$ and $\theta\in\RR$, we have
$|\frac{e^{-\lambda}}2 + \cos\theta|\le 2$, so that as $\lambda\ra
+\infty$, a first order approximation gives
\begin{equation}\label{eq:approx}
  \ln(\cosh\lambda+\cos\theta)=
  \ln\Big(\frac{e^\lambda}2+\frac{e^{-\lambda}}2+\cos\theta\Big)
  =\lambda-\ln 2+\bigO(e^{-\lambda})\,.
\end{equation}

The only unit normal vectors to $\wt \Delta$ that have a nontrivial
stabilizer in $\Ga_{\!\OOO\!_K}$ are the finitely many tangent vectors
$v_u$ at $(0,1)$ of the oriented geodesic lines with points at
infinity $u$ and $-u$ for $u\in\OOO_K^\times$, stabilized by the
element $\begin{bsmallmatrix} \ \,0&u\\-\overline u&0
\end{bsmallmatrix}$. The number of common perpendiculars between
$\wt \Delta$ and its images by the elements of $\Ga_{\!\OOO\!_K}$,
whose initial tangent vectors are fixed to be $v_u$, grows at most
linearly in their length. In particular, all multiplicities (defined
in Section \ref{sec:background}) of the common perpendiculars between
$\Delta$ and $\Delta$ in $M_{\OOO\!_K}$ are equal to $1$, except for
a number of them that is at most linear in their length.  A formula due to
Humbert for the volume of $M_{\OOO\!_K}=\Ga_{\!\OOO\!_K}\bs\htr$ gives
\[
\Vol(M_{\OOO\!_K})=
\frac{1}{4\pi^2}\;|D_K|^{3/2}\,\zeta_K(2)\;,
\]
see for instance Sections 8.8, 9.6 of \cite{ElsGruMen98}.  Using $n=3$ and
Equation \eqref{eq:stabfixDelta}, let us define
\begin{equation}\label{eq:cstcKdef}
  c_K=\frac{(n-1)\;\pi^{\frac{n}{2}-1}\;\Ga(\frac{n}{2})\,
    \iota_{\rm rev}(\Delta)^2}
{2^{n+1}\;\Ga(\frac{n+1}{2})^2\;m(\Delta)^2\;\Vol M_{\OOO\!_K}}
=\frac{\pi^3}{|\OOO_K^\times|^2\,|D_K|^{\frac 32}\, \zeta_K(2)}\,.
\end{equation}
By Theorem \ref{theo:divergentperp2} applied with $n=3$,
$M=M_{\OOO\!_K}$ and $D^-=D^+=\Delta$, we have
\begin{align}
\N_{\Delta,\Delta}(s)&=\card\big\{[\ga]\in\Ga_{\wt \Delta}\bs\Ga_{\!\OOO\!_K}/
\Ga_{\wt \Delta} : 0<d(\wt \Delta,\ga\,\wt \Delta)\leq s\big\}+\bigO(s)
\nonumber \\&=c_K\;s^2e^{2 s}+ \bigO(s\,e^{2 s})\,.
\label{eq:bianchicountdownstairs}
\end{align}

Note that if $\ln(4\, \sqrt{N}\,)<\lambda_\ga +\bigO(e^{-\lambda_\ga}) \le
\ln(4N)$, then $\lambda_\ga \geq \ln(4\,\sqrt{N}\,)+\bigO(1)$ hence
$e^{-\lambda_\ga} =\bigO(N^{-\frac 12})$. By bootstrap, we then obtain  
\begin{equation}\label{eq:bootstrap}
\lambda_\ga\leq \ln(4N)+ \bigO(N^{-\frac 12}) =\ln(4N+
\bigO(\sqrt{N}))\,.
\end{equation}
Using, in the following computations, respectively

\noindent$\bullet$~ Equations \eqref{eq:ddKtoSLO} and
\eqref{eq:complexlengthbianchi} for the first equality,

\noindent$\bullet$~ the facts that the kernel of the isometric action
of $\SL_2 (\OOO_K)$ on $\htr$ is the subgroup $\{\pm \id\}$ with order
$2$, that $\Ga_{\!\OOO\!_K}=\SL_2(\OOO_K) /\{\pm \id\}$, that the
assumptions on $\ga$ on the second line depend only on its double class
$[\ga]$ in $\Ga_{\wt \Delta}\bs\Ga_{\!\OOO\!_K}/\Ga_{\wt \Delta}$ and
that $|\Ga_{\wt \Delta}|=|\OOO_K^\times|$ by Equation
\eqref{eq:stabfixDelta} for the second equality,

\noindent$\bullet$~ Equation \eqref{eq:approx} for the third equality,

\noindent$\bullet$~ a partition of the set $\{[\ga]\in\Ga_{\wt \Delta}
\bs\Ga_{\!\OOO\!_K}/\Ga_{\wt \Delta}:\lambda_\ga+
\bigO(e^{-\lambda_\ga}) \le \ln(4N)\}$ into its elements 
with $\lambda_\ga+\bigO(e^{-\lambda_\ga})> \ln(4\,\sqrt{N}\,)$ satisfying Equation \eqref{eq:bootstrap}, and those with
$\lambda_\ga+\bigO(e^{-\lambda_\ga})\leq \ln(4\,\sqrt{N}\,)$ that are easily seen to satisfy
$\lambda_\ga\leq\ln(4\sqrt{N}\,)+\bigO(1)$, for the fourth equality,

\noindent$\bullet$~ Equation \eqref{eq:bianchicountdownstairs} for the
fifth equality and Equation \eqref{eq:cstcKdef} for the last one,

\noindent we have
\begin{align} \label{eq:Motohashigeneral}
  & \frac{1}{|\OOO_K^\times|^2} \sum_{\substack{k\in\OOO_K\sm\{0,1\}\\|k|\le N}}
  \nod_K(k)\,\nod_K(k-1)
  \nonumber \\
  =\;&\frac{1}{|\OOO_K^\times|^2}
\card\Big\{\ga\in\SLOK:\begin{array}{l}
\partial_\infty(\ga\wt \Delta)\cap\partial_\infty\wt \Delta=\emptyset
\\\cosh\lambda_\ga+\cos\theta_\ga\le 2N\end{array}\Big\}
\nonumber \\
=\;&2\card\Big\{[\ga]\in\Ga_{\wt \Delta}\bs\Ga_{\!\OOO\!_K}/\Ga_{\wt \Delta}:
\begin{array}{l}
\partial_\infty(\ga\wt \Delta)\cap\partial_\infty\wt \Delta=\emptyset
\\\cosh\lambda_\ga+\cos\theta_\ga\le 2N\end{array}\Big\}
\nonumber \\
=\;&2\card\Big\{[\ga]\in\Ga_{\wt \Delta}\bs\Ga_{\!\OOO\!_K}/\Ga_{\wt \Delta}:
\begin{array}{l}
\partial_\infty(\ga\wt \Delta)\cap\partial_\infty\wt \Delta=\emptyset
\\\lambda_\ga+\bigO(e^{-\lambda_\ga}) \le \ln(4N)\end{array}\Big\}
\nonumber \\
=\;&2\,\N_{\Delta,\Delta}\big(\ln(4N+\bigO(\sqrt{N}\,))\big)+
\bigO\big(\N_{\Delta,\Delta}(\ln(4\,\sqrt{N}\,)+\bigO(1))\big)
\nonumber \\
=\;&2\,c_K\,\ln^2(4N+\bigO(\sqrt{N}\,))(4N+\bigO(\sqrt{N}\,))^2
\nonumber \\
&\!\!\!\!\!\!+\!\bigO\!\big(\ln(4N\!+\!\bigO(\sqrt{N}\,))(4N\!+\!\bigO(\sqrt{N}\,))^2\big)\!
+\!\bigO\!\big((\ln(4\sqrt{N})+\bigO(1))^2(4\sqrt{N}\,)^2\big)
\nonumber \\
=\;&\frac{32\pi^3}{|\OOO_K^\times|^2\,|D_K|^{\frac 32}\,
  \zeta_K(2)}(\ln N)^2N^2+\bigO((\ln N)N^2)\;.
\end{align}
As the sums $\sum_{\substack{k\in\OOO_K\ssm\{0,-1\}\\|k|\le N}}
\nod_K(k) \,\nod_K(k+1)$ and
$\sum_{\substack{k\in\OOO_K\ssm\{0,1\}\\ |k|\le N}}
\nod_K(k)\,\nod_K(k-1)$ have the same asymptotic behaviour, Theorem
\ref{theo:mainarithintro} in the introduction follows by taking
$N=\lfloor \sqrt{X}\rfloor$ and canceling the first and last factors
$\frac{1}{|\OOO_K^\times|^2}$ from Equation
\eqref{eq:Motohashigeneral}.
\cqfd

\brema\label{rem:Moto}{\rm We take $K=\QQ(i)$ in these remarks. In
  this case, $D_K=-4$ and $|\OOO_K^\times|=4$, and Equation
  \eqref{eq:Motohashigeneral} becomes
$$
\sum_{\substack{k\in\OOO_K\sm\{0,1\}\\|k|\le N}}\nod_K(k)\,\nod_K(k-1) =
\frac{4\pi^3}{\zeta_K(2)}(\ln N)^2N^2+\bigO((\ln N)N^2)\;.
$$

\begin{center}
\begin{overpic}[trim=160 0 10 0, clip,width=0.95\textwidth,tics=10]
{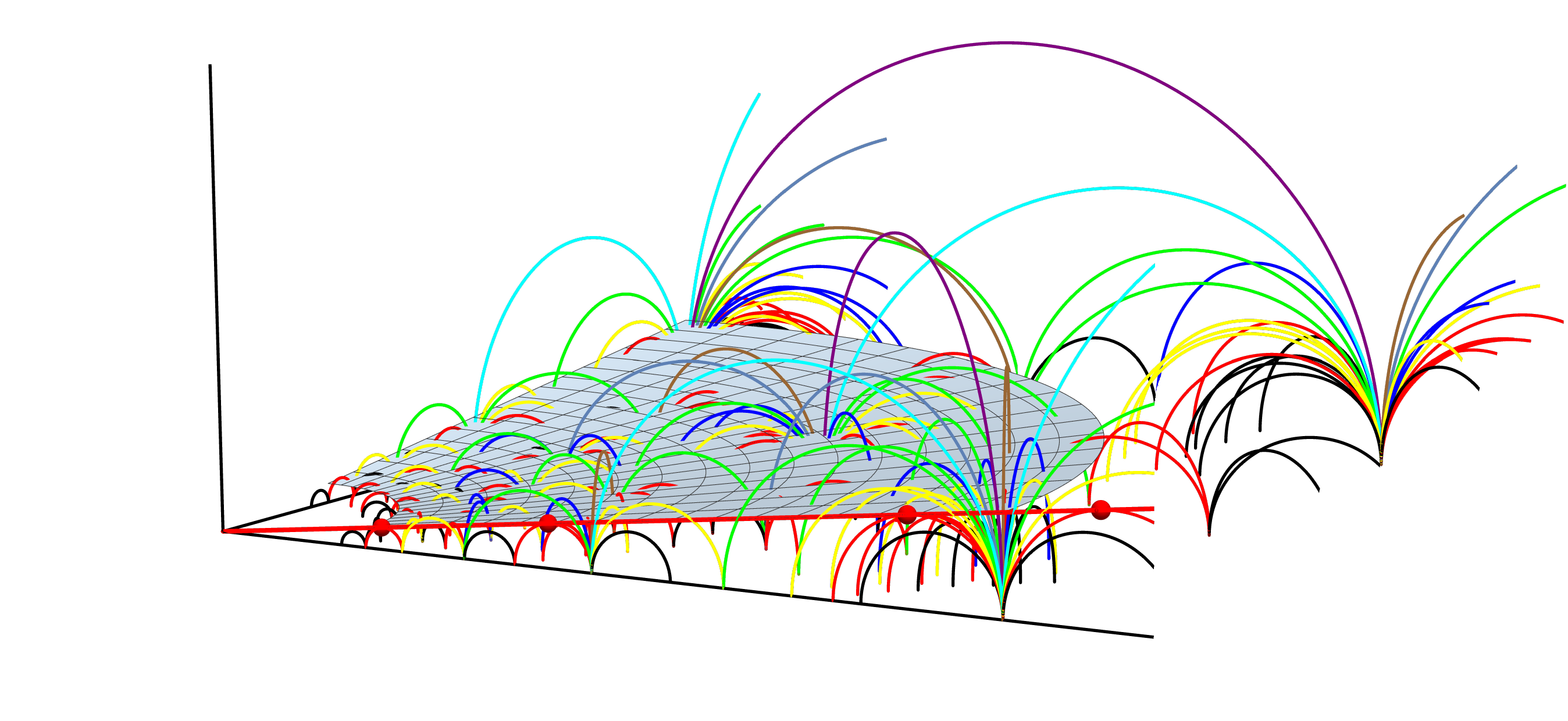}
  \put (1.5,11) {$0$}
 \put (19,8.5) {$\frac 13$}
  \put (28.3,7.5) {$\frac 12$}
   \put (38,6.5) {$\frac 23$}
  \put (58.5,4.5) {$1$}
\end{overpic}
\end{center}
\vspace*{-1.3cm}\addtocounter{fig}{1}
\begin{center}
{\small Figure \arabic{fig}~: \hypertarget{Bianchicommperp}{Translates
    of $\wt\Delta$ by the Gaussian Bianchi group $\PSL_2(\ZZ[i])$}.}
\end{center}

\noindent
\hypertarget{Moto1}{(1)} Figure
\hyperlink{Bianchicommperp}{\arabic{fig}}
shows $\Ga_{\!\OOO\!_K}$-translates of $\wt \Delta$ with points at
infinity in the sector of $\CC$ defined by the inequalities $\Re
z\ge0$ and $\Im z\ge0$, that are at distance at most $\arcosh(9)$ from
$\wt \Delta$. These translates correspond to $|ad|\le 5$ in the
notation of the above proof of Theorem \ref{theo:mainarithintro}. The
grey surface in Figure
\hyperlink{Bianchicommperp}{\arabic{fig}}
is a truncated sector of the boundary of the
$\arcosh(9)$-neighbourhood of $\wt \Delta$.  Four of the six
$\PSLZ$-translates in $\hdr$ at distance $\arcosh(9)$ from $\wt
\Delta$, shown in Figure
\addtocounter{fig}{-1}\hyperlink{autocommperpDelta}{\arabic{fig}}\addtocounter{fig}{1}
after Lemma \ref{lem:travaildivgeodmodularbis}, are now visible as the
red arcs in the foreground of Figure
\hyperlink{Bianchicommperp}{\arabic{fig}}
with the points of intersection with the grey surface marked with red
points.

\medskip 
\renewcommand{\Motonod}{d}
\noindent \hypertarget{Moto2}{(2)} In this remark, we relate Theorem
\ref{theo:mainarithintro} with Motohashi's conjecture stated in the
third centered formula on page 277 of \cite{Motohashi01}, starting by
recalling the relevant definitions.\footnote{See the line after
Equation (9.7) in loc.~cit., that says that Motohashi's divisor
function $d$ is exactly our $d_{\QQ(i)}$ that we define below.} Let
$\I^+_K$ be the set of nonzero (integral) ideals of $\OOO_K$, and let
$\Nr: \I^+_K\ra\NN\ssm\{0\}$ be the ideal norm, defined for every
$\aaa\in \I^+_K$ by $\Nr(\aaa)=[\OOO_K:\aaa]$. Let $\Motonod_K:
\I^+_K\to\NN$ be the {\em number of divisors function} of nonzero
ideals of $\OOO_K$, defined by $\Motonod_K(\aaa)=\card\{\bbb \in
\I^+_K:\bbb\mid\aaa\}$, so that $\zeta_K(s)^2=\sum_{\aaa\in \I^+_K}
\frac{\Motonod_K(\aaa)} {\Nr(\aaa)^s}$ for $\Re s>1$. For every
$x\in\OOO_K\ssm\{0\}$, let $\Nr(x)=\Nr(x\OOO_K)=|x|^2$ be the
algebraic norm and $\Motonod_K(x) =\Motonod_K(x\OOO_K)$.  Note that
when $\OOO_K$ is principal, and in particular when $K= \QQ(i)$, we
have $\Motonod_K(x)=\frac{\nod_K(x)} {|\OOO_K^\times|}$.  Theorem
\ref{theo:mainarithintro} when $K=\QQ(i)$ becomes
\begin{equation}\label{eq:motohashiconj}
\sum_{x\in\OOO_K\,\ssm\,\{0,-1\}\,:\; \Nr(x)\le X} \Motonod_K(x)\,\Motonod_K(x+1)
=\frac 1{16}\frac{\pi^3}{\zeta_K(2)}\; X(\ln X)^2+\bigO(X \ln X)\,.
\end{equation}

This confirms Motohashi's conjecture up to the usual multiplicative
factor $\frac 1{16}=\frac 1{|\OOO_K^\times|^2}$ in the particular case
when $f=1$ in his notation. See also \cite{SavVar03} for a similar
result on 
\[
\sum_{k\in\OOO_K\ssm\{0,-f\}\,,\; \Nr(k)\le X}\Motonod_K(k)\,\Motonod_K(k+f)
\]
for all $f$, where the constant term in front of $X(\ln X)^2$ in
Equation \eqref{eq:motohashiconj} appears in a more complicated form
than above, and \cite[Theo.~6.8]{DasGonMuk26}. See for instance
\cite{GorNev15} for related counting problems of integral points on
homogeneous affine algebraic varieties, as the one in $\M_2(\RR)$
defined by the equation $\det Y=f$ in the variable $Y\in\M_2(\RR)$ for
a fixed $f\in\ZZ$.}

\medskip
\noindent \hypertarget{Moto3}{(3)} Numerical computations of the
ratio
\[
R(N)=\frac{4\,\zeta_K(2)}{\pi^3\;N^2(\ln N)^2}\;
\sum_{k\in\OOO_K\ssm\{0,-1\},\;|k|\le N} \Motonod_K(k)\,\Motonod_K(k+1)\,,
\]
for $K=\QQ(i)$ show that
\[
R(N)\simeq 1.213, 1.195, 1.18 \;\text{and}\; 1.167 \quad\text{when}\quad
N=2000, 4000, 8000\;\text{and}\;16000
\]
respectively.  This slow convergence of $N(R)$ to $1$ as $N\ra+\infty$
is similar to the case of integers: In Equation \eqref{eq:badpz}, the
ratio
\[
\frac{ \sum_{k=1}^n\nod(k)\,\nod(k+1)
  }{\frac 6{\pi^2}\, n(\ln n)^2}
\]
is approximately $1.18$ when $n=10^6$, and the ratio decreases closer
to $1$ very slowly, since the order of the second term  in the development
differs from the main term order only by a logarithmic term.  On the
other hand, the ratio
\begin{equation}\label{eq:Z-ratio}
  \frac{ \sum_{k=1}^n\nod(k)\,\nod(k+1)}
       {\frac 6{\pi^2}\, n(\ln n)^2+a_1\,n\ln n}
\end{equation}
is approximately $0.997$ when $n=10^6$, giving already a much better
approximation.

The values of the ratio 
\[
\frac{\sum_{k\in\OOO_K\ssm\{0,-1\},\;|k|\le N} \Motonod_K(k)\,\Motonod_K(k+1)}
     {\frac{\pi^3}{4\,\zeta_K(2)}\;N^2(\ln N)^2+8.37\,N^2\ln N}
\]
analogous to the one in Equation \eqref{eq:Z-ratio} at $N=2000, 4000,
8000,16000$ are $1.00016$, $1.0001$, $1.00001$ and $0.99938$.  This
leads one to speculate a development similar to Equation
\eqref{eq:badpz}
\[
\sum_{k\in\OOO_K\ssm\{0,-1\},\;|k|\le N} \Motonod_K(k)\,\Motonod_K(k+1)=
\frac {\pi^3}{4\,\zeta_K(2)}\;N^2(\ln N)^2+ A_1N^2\ln N
+\smallo(N^2\ln N)\,,
\]
with $A_1\approx 8.4$.  
\erema

{\small \bibliography{../biblio} }

\bigskip
{\small
\noindent \begin{tabular}{l} 
Department of Mathematics and Statistics, P.O. Box 35\\ 
40014 University of Jyv\"askyl\"a, FINLAND.\\
{\it e-mail: jouni.t.parkkonen@jyu.fi}
\end{tabular}

\medskip\noindent\begin{tabular}{l}
Laboratoire de mathématique d'Orsay, UMR 8628 CNRS,\\
Universit\'e Paris-Saclay, 91405 ORSAY Cedex, FRANCE\\
{\it e-mail: frederic.paulin@universite-paris-saclay.fr}
\end{tabular}
}

\end{document}